\documentclass[11pt,reqno]{amsart}
\usepackage[T1]{fontenc}
\usepackage[utf8]{inputenc}
\usepackage{lmodern}
\usepackage[margin=1.2in]{geometry}
\usepackage{amsmath,amssymb,amsthm,mathtools,booktabs,microtype,tikz}
\usepackage[hidelinks]{hyperref}
\newtheorem{thm}{Theorem}

\newtheorem{cor}[thm]{Corollary}

\theoremstyle{definition}
\newtheorem{defn}[thm]{Definition}
\newtheorem{rem}[thm]{Remark}
\newcommand{\Z}{\mathbb{Z}}\newcommand{\R}{\mathbb{R}}\newcommand{\C}{\mathbb{C}}\newcommand{\F}{\mathbb{F}}
\newcommand{\ip}[2]{\langle #1,#2\rangle}
\newcommand{\Tr}{\operatorname{Tr}}
\newcommand{\A}{\mathcal{P}}\newcommand{\one}{\mathbf{1}}
\newcommand{\ASL}{\mathrm{ASL}}\newcommand{\AGL}{\mathrm{AGL}}\newcommand{\SL}{\mathrm{SL}}
\title[Nine points, the area of triangles and $E_8$]{Nine points, the area of triangles\\ and the Okubo product on $E_8$}
\author{D. Corradetti}
\address{Grupo de F\'\i sica Matem\'atica, Instituto Superior T\'ecnico, Av. Rovisco Pais, 1049-001 Lisboa, Portugal}
\address{Departamento de Matem\'atica, Universidade do Algarve, Campus de Gambelas, 8005-139 Faro, Portugal}
\begin{document}
\begin{abstract}
The Okubo algebra is usually introduced through $3\times3$ matrices or through octonions twisted by an automorphism of order three. We show that on the $E_8$ lattice it can be defined with much less: nine points and the area of their triangles. If the points are those of the affine plane over the field with three elements, then the coefficient of the product at a triple of points is $1$, $-1$ or $0$ according to whether the oriented area of the triangle is $0$, $1$ or $2$. The integrality of the product becomes a one-line argument modulo three, its $216$ automorphisms are the affine maps that preserve the areas, and its twelve idempotents are the lines. Up to sign and order of the factors, it is the only composition product with this symmetry. We then show that the plane is not a choice. For every integral symmetric composition on $E_8$ the cubic form $\ip{x}{x*x}$ is linear modulo three; in the para-octonionic case it is represented by one shortest vector, the paraunit, while in the Okubo case by nine shortest vectors, which are the nine points.
\end{abstract}
\maketitle

\section{Introduction and motivations}
Few objects in mathematics are met as often as the $E_8$ lattice, and few of its descriptions are as fruitful as the one given by the integral octonions \cite{Co46,CS03}. The same lattice carries also two multiplications without unit which compose with the norm and for which the norm is associative: the para-octonionic and the Okubo product \cite{Cor26,CM26}. While the octonionic products have the Fano plane as their well-known emblem, the Okubo product is usually introduced through a detour, i.e., either from the traceless Hermitian matrices of order three \cite{Ok78}, where $E_8$ is hidden, or from the octonions and an automorphism of order three \cite{Pe69}, where the symmetry is hidden.

In this work we show that the Okubo algebra has its own emblem, which is even simpler than the Fano plane. It is the affine plane of order three, that is a square of nine points with twelve lines. What plays the role of the orientation of the Fano lines is the \emph{area} of the triangles, an element of $\F_3$. The rule fits in one line:
\begin{equation}\label{eq:rule}
\text{area }0\mapsto 1,\qquad \text{area }1\mapsto -1,\qquad \text{area }2\mapsto 0.
\end{equation}

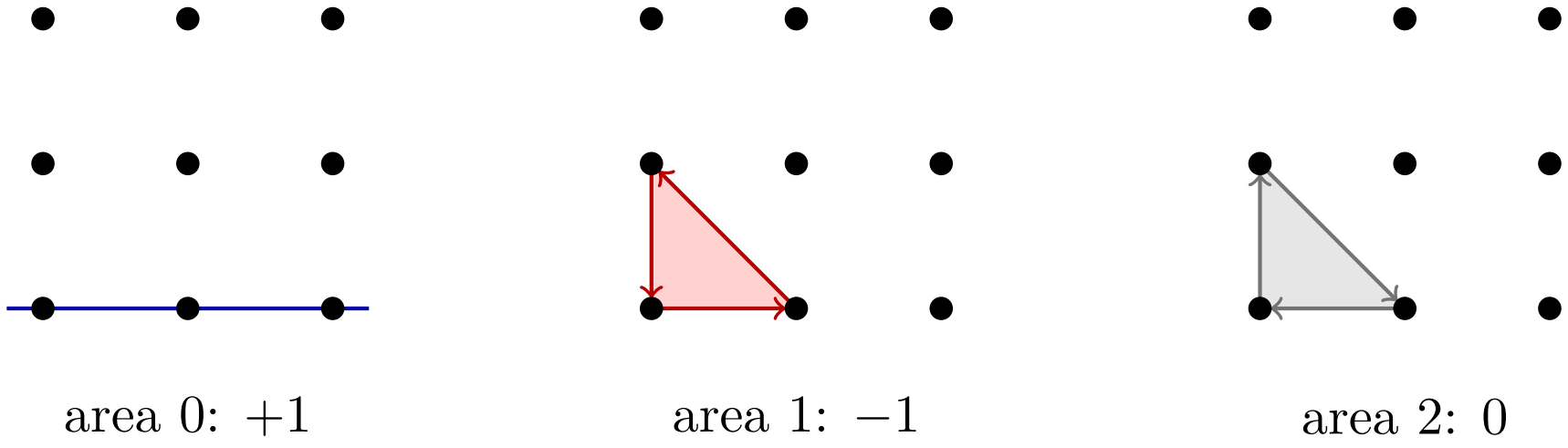
\begin{figure}[t]
\centering
\begin{tikzpicture}[scale=1.05,pt/.style={circle,fill=black,inner sep=1.7pt}]
\begin{scope}
\draw[thick,blue!65!black] (-.25,0)--(2.25,0);
\foreach \x in {0,1,2}\foreach \y in {0,1,2}\node[pt] at (\x,\y){};
\node at (1,-.75){area $0$: $+1$};
\end{scope}
\begin{scope}[xshift=4.2cm]
\fill[red!18] (0,0)--(1,0)--(0,1)--cycle;\draw[thick,red!70!black,->] (0,0)--(.93,0);\draw[thick,red!70!black,->](1,0)--(.05,.95);\draw[thick,red!70!black,->](0,1)--(0,.07);
\foreach \x in {0,1,2}\foreach \y in {0,1,2}\node[pt] at (\x,\y){};
\node at (1,-.75){area $1$: $-1$};
\end{scope}
\begin{scope}[xshift=8.4cm]
\fill[black!10] (0,0)--(1,0)--(0,1)--cycle;\draw[thick,black!55,->] (0,0)--(0,.93);\draw[thick,black!55,->](0,1)--(.95,.05);\draw[thick,black!55,->](1,0)--(.07,0);
\foreach \x in {0,1,2}\foreach \y in {0,1,2}\node[pt] at (\x,\y){};
\node at (1,-.75){area $2$: $0$};
\end{scope}
\end{tikzpicture}
\caption{The Okubo product on $E_8$. The coefficient of a triple of points depends only on the oriented area of the triangle, computed in $\F_3$. Triples with repeated points have area zero.}\label{fig:rule}
\end{figure}

As a consequence many facts that required a proof or a calculation become visible. The norm is associative since the area of a triangle does not change under a cyclic rotation of its vertices; exchanging the factors reverses the area; the Hessian group of order $216$ is the group of affine maps with determinant one; the idempotents are the lines, and two of them are orthogonal when the lines meet and have product $-1$ when they are parallel. Table~\ref{tab:dict} summarises the dictionary.

\begin{table}[b]
\centering
\begin{tabular}{ll}
\toprule
Affine plane of order three & Okubo product on $E_8$\\\midrule
$72$ ordered pairs of points & $72$ roots with $\ip{r}{r*r}=0$, a system $A_8$\\
$12$ lines & $12$ idempotents\\
$72$ triangles & $72$ roots with $\ip{r}{r*r}=-1$\\
cyclic rotation of a triangle & associativity of the norm\\
$216$ maps preserving the area & automorphisms\\
$216$ maps reversing the area & anti-automorphisms\\
$9$ points & $9$ shortest vectors of the class of the cube, Thm.~\ref{thm:fermat}\\\bottomrule
\end{tabular}
\vspace{2mm}
\caption{Synoptic table of the dictionary. The roots are completed by the opposites of lines and triangles, $72+2\cdot(12+72)=240$.}\label{tab:dict}
\end{table}

\subsection*{Relation with previous work.} The ingredients are classical and we want to be clear on what is not new. The model of $E_8$ over $A_8$ is in \cite{CS99}. The operators attached to the points of the plane, and the phase of the trace of three of them, belong to the theory of the discrete Wigner function \cite{Wo87,Gr06}. Elduque characterised the Okubo algebras with \emph{isotropic} norm by a grading over $(\Z/3)^2$ in which the coefficients are again $1,-1,0$ according to a determinant \cite{El22}; the relation with (\ref{eq:rule}) is discussed in Remark~\ref{rem:elduque}. The interpretation of the twelve idempotents as four mutually unbiased bases is in \cite{Si26}, while the incidence between them and the nine involutions was found by the author in a companion manuscript in preparation. A combinatorial shadow of the split algebra, where the signs are forgotten and the symmetry group is $\SL_2(3)$, was studied by Knus and Tignol in the context of the field with one element \cite{KT13}. Finally, that the form $\ip{x}{x*x}$ is semilinear over fields of characteristic three is known in the theory of symmetric compositions \cite{KMRT,El18}. To our knowledge, what is new here is the integral product on $E_8$ defined by the areas, the proof of its integrality, its uniqueness (Theorem~\ref{thm:unique}), and the intrinsic recovery of the nine points (Theorem~\ref{thm:fermat}).

\section{The product of the areas}
Let $\A=\F_3^2$ be the affine plane of order three. Given three points $p=(p_1,p_2)$, $q$ and $r$, their \emph{area} is
\begin{equation}\label{eq:area}
[pqr]=\det(q-p,\,r-p)=\det(p,q)+\det(q,r)+\det(r,p)\in\F_3 .
\end{equation}
It vanishes when the points are aligned or not distinct, it is invariant under cyclic permutations, and it changes sign when two points are exchanged. We then set $c(0)=1$, $c(1)=-1$, $c(2)=0$. Note that $c(a)$ is nothing but the representative of $1+a$ in $\{-1,0,1\}$, so that
\begin{equation}\label{eq:mod}
c([pqr])\equiv 1+[pqr]\pmod 3 .
\end{equation}

Now consider the real functions on $\A$ with sum zero, i.e., the space $W=\{x\in\R^9:\sum x_p=0\}$ with the standard scalar product $\ip{x}{y}=\sum x_py_p$ and norm $n(x)=\frac12\ip{x}{x}$. Write $\delta_p$ for the function concentrated in $p$, $\one$ for the constant function one, and $\one_S$ for the characteristic function of a set $S$. The lattice of the integral functions is $A_8$, with roots $\delta_p-\delta_q$, and it is a classical fact that adding the functions
\begin{equation}\label{eq:triples}
e_S=\one_S-\tfrac13\one,\qquad |S|=3,
\end{equation}
one obtains the lattice $L=E_8$, whose $240$ roots are the $72$ differences $\delta_p-\delta_q$ and the $168$ functions $\pm e_S$ \cite{CS99}. Up to this point the nine coordinates are only nine labels. The plane comes in with the product.

\begin{defn}\label{def:product}
The \emph{product of the areas} on $W$ is the bilinear product defined by
\begin{equation}\label{eq:product}
\ip{x*y}{z}=\frac13\,T(x,y,z),\qquad T(x,y,z)=\sum_{p,q,r\in\A}c([pqr])\,x_p\,y_q\,z_r .
\end{equation}
\end{defn}

Since the area is invariant under rotations we have immediately $\ip{x*y}{z}=\ip{x}{y*z}$. The factor $\frac13$ seems to be an obstacle to integrality, but the area takes care of it.

\begin{thm}\label{thm:main}
The lattice $E_8$ is closed under the product of the areas. Moreover $n(x*y)=n(x)n(y)$, and $(W,*)$ is the compact real Okubo algebra.
\end{thm}
\begin{proof}
\emph{Integrality.} The lattice is unimodular, so it is enough to show that $T$ takes values in $3\Z$ on $L$. If $x,y,z\in A_8$, by (\ref{eq:mod}) and (\ref{eq:area})
\[
T(x,y,z)\equiv\sum_{p,q,r}\bigl(1+\det(p,q)+\det(q,r)+\det(r,p)\bigr)x_py_qz_r\equiv0\pmod 3,
\]
because every term of the parenthesis does not depend on at least one of the three points, and the sum over that point is zero. The rest of $L$ is generated by a single vector $e=e_\ell$, where $\ell$ is a line. For fixed $p\neq q$ the area $[pqr]$ takes each value three times as $r$ varies, while for $p=q$ it is always zero; hence
\begin{equation}\label{eq:marg}
T(x,y,\one)=9\sum_px_py_p
\end{equation}
for all functions $x$ and $y$, and the same holds, by rotation, when $\one$ is in another place. For $x,y\in A_8$ this gives $T(x,y,e)=T(x,y,\one_\ell)-3\ip{x}{y}$, and modulo three the only term of $T(x,y,\one_\ell)$ which survives the sums over $p$ and $q$ is $\sum\det(p,q)x_py_q$, which appears $|\ell|=3$ times. In the same way $T(x,e,e)=T(x,\one_\ell,\one_\ell)-6\ip{x}{\one_\ell}$, and modulo three the first summand contains only terms that are multiplied by $|\ell|$ or by $\sum x_p=0$. Finally, all areas inside $\ell$ vanish and therefore $T(e,e,e)=27-27+9-3=6$. The other cases follow by rotation.

\emph{Composition.} Let $\omega=e^{2\pi i/3}$ and for $p=(a,b)$ let $A_p$ be the operator on $\C^3$, with basis indexed by $k\in\F_3$, given by
\begin{equation}\label{eq:Ap}
A_p\,|k\rangle=\omega^{-b(k-a)}\,|2a-k\rangle .
\end{equation}
These are the phase-point operators of a three-level system. They are Hermitian, $A_p^2=1$, $\Tr A_p=1$ and $\Tr(A_pA_q)=3\delta_{pq}$. A product of three of them sends $|k\rangle$ to a multiple of $|2(p_1-q_1+r_1)-k\rangle$, so that only $k=p_1-q_1+r_1$ contributes to the trace, and collecting the exponents one finds
\begin{equation}\label{eq:trace}
\Tr(A_pA_qA_r)=\omega^{[pqr]} .
\end{equation}
The map $x\mapsto X=\sum x_pA_p$ sends $W$ onto the traceless Hermitian matrices, with $\ip{x}{y}=\frac13\Tr(XY)$. On these matrices the Okubo product is \cite{Ok78,KMRT}
\begin{equation}\label{eq:okubo}
X*Y=\mu XY+\overline\mu\,YX-\tfrac13\Tr(XY)\,1,\qquad \mu=\tfrac{1}{\sqrt3}e^{\pi i/6},
\end{equation}
which is a composition for $n(X)=\frac16\Tr(X^2)$. Since $Z$ is traceless,
\[
\tfrac13\Tr\bigl((X*Y)Z\bigr)=\tfrac13\sum_{p,q,r}2\operatorname{Re}\bigl(\mu\,\omega^{[pqr]}\bigr)x_py_qz_r ,
\]
and $2\operatorname{Re}(\mu\,\omega^{a})=\frac{2}{\sqrt3}\cos\bigl(\frac\pi6+\frac{2\pi a}{3}\bigr)$ is equal to $1,-1,0$ for $a=0,1,2$. This is exactly $c(a)$.
\end{proof}

It is quite surprising that the rule (\ref{eq:rule}) is hidden in three values of a cosine. By the uniqueness of the Okubo product on $E_8$, claimed in a manuscript of the author under submission, the product of the areas must be isomorphic to the one of \cite{Cor26} on the Coxeter--Dickson order. We did not rely on this, and an explicit isomorphism was found by computer (Section~\ref{sec:ver}).

\begin{cor}\label{cor:sym}
Every affine map of $\A$ with determinant one is an automorphism of $(E_8,*)$, and every affine map with determinant minus one is an anti-automorphism. The integral idempotents are the twelve functions $e_\ell$ with $\ell$ a line; $\ip{e_\ell}{e_m}=|\ell\cap m|-1$, so that parallel lines give a triangle $A_2$ and the four directions give four orthogonal triangles.
\end{cor}
\begin{proof}
The first statement is clear, since $c([qpr])=c(-[pqr])$. For the second, note that $T(e_\ell,e_\ell,e_\ell)=6$ gives $\ip{e_\ell*e_\ell}{e_\ell}=2$, and both $e_\ell$ and $e_\ell*e_\ell$ have squared length $2$; hence they coincide. Conversely, a nonzero integral idempotent has norm one, so it is a root $r$ with $\ip{r*r}{r}=2$. If $r=\delta_p-\delta_q$ all the areas vanish and $T(r,r,r)=(1-1)^3=0$. If $r=e_S$ with $S$ a triangle, among the $27$ ordered triples of points of $S$ there are $21$ with a repetition and three for each nonzero area, so that (\ref{eq:marg}) gives $T(r,r,r)=(21-3)-27+9-3=-3$ and $\ip{r*r}{r}=-1$. Only the lines are left.
\end{proof}

The groups $\ASL_2(3)=\F_3^2\rtimes\SL_2(3)$ and $\AGL_2(3)$ have order $216$ and $432$. We will see in Corollary~\ref{cor:aut} that there are no other automorphisms: nothing is lost in passing to the plane. The products of the roots are geometrical as well. For instance
\begin{equation}\label{eq:arrow}
(\delta_p-\delta_q)*(\delta_p-\delta_q)=-e_{\ell},\qquad \ell=\text{ the line through $p$ and $q$},
\end{equation}
while the square of a triangle is again a triangle.

\section{Uniqueness}
Note that neither the associativity of the norm nor any classification of composition algebras is assumed in the following. In (\ref{eq:rule}) the three values $1,-1,0$ look like a choice. The following result shows that there was none.

\begin{thm}\label{thm:unique}
Let $\star$ be a bilinear product on $W$ such that $n(x\star y)=n(x)n(y)$ and such that every affine map with determinant one is an automorphism. Then $x\star y$ is one of the four products $\pm\,x*y$ and $\pm\,y*x$.
\end{thm}
\begin{proof}
Put $G=\ASL_2(3)$. The form $\ip{x\star y}{z}$ is $G$-invariant and, composed with the projection on $W$, it is the restriction of an invariant form on $\R^9$. The group $G$ is transitive on points, on pairs of distinct points, on ordered triples of distinct aligned points and on ordered triples of given nonzero area. The triples with exactly two equal points can be eliminated, since on $W$ we have $\sum_{p\neq q}x_py_pz_q=-\sum_px_py_pz_p$, and in the same way for the other positions. Moreover, the sum over all triples vanishes on $W$, so that only the difference between area $1$ and area $2$ matters. We are left with three real parameters,
\begin{equation}\label{eq:abc}
\ip{x\star y}{z}=\alpha\sum_{p}x_py_pz_p+\beta\sum_{\text{aligned}}x_py_qz_r+\gamma\sum_{p,q,r}s([pqr])\,x_py_qz_r ,
\end{equation}
where the second sum is on the ordered triples of distinct aligned points, $s(0)=0$, $s(1)=1$ and $s(2)=-1$. Let us impose $\ip{x\star y}{x\star y}=\frac12\ip xx\ip yy$ on a few vectors. Let $\{p,q,r\}$ be a line. For $x=y=\delta_p-\delta_q$ the product is the projection on $W$ of $\alpha(\delta_p+\delta_q)-2\beta\delta_r$, and we obtain
\begin{equation}\label{eq:I}
2\alpha^2+4\beta^2-\tfrac49(\alpha-\beta)^2=2 .
\end{equation}
For $x=\delta_p-\delta_q$ and $y=\delta_p+\delta_q-2\delta_r$ the product is $(\alpha+2\beta)(\delta_p-\delta_q)\pm6\gamma(\one_m-\one_{m'})$, where $m$ and $m'$ are the two lines parallel to the given one, and
\begin{equation}\label{eq:III}
(\alpha+2\beta)^2+108\gamma^2=3 .
\end{equation}
Finally, let $a,b$ be two vectors of $\F_3^2$ with $\det(a,b)=1$, and take $x=\delta_0-\delta_a$ and $y=\delta_0-\delta_b$. The product is the projection on $W$ of
\[
\alpha\delta_0-(\beta+3\gamma)(\delta_{-a}+\delta_{-b})+(\beta-3\gamma)\delta_{-a-b},
\]
while $y\star x$ is obtained by changing the sign of $\gamma$. Both have squared length $2$. The difference and the sum of the two conditions are
\begin{equation}\label{eq:IV}
\gamma(\alpha+2\beta)=0,\qquad \alpha^2+3\beta^2+18\gamma^2-\tfrac19(\alpha-\beta)^2=2 .
\end{equation}
If $\gamma=0$, then (\ref{eq:I}) and the second of (\ref{eq:IV}) become $14\alpha^2+8\alpha\beta+32\beta^2=18$ and $8\alpha^2+2\alpha\beta+26\beta^2=18$. By subtraction $\alpha^2+\alpha\beta+\beta^2=0$, hence $\alpha=\beta=0$, which is absurd. Therefore $\alpha=-2\beta$, and then (\ref{eq:III}) gives $\gamma=\pm\frac16$ while (\ref{eq:I}) gives $\beta=\pm\frac12$. There are at most four products. On the other hand $\pm\,x*y$ and $\pm\,y*x$ have the required properties by Theorem~\ref{thm:main} and Corollary~\ref{cor:sym}, and they are distinct, since $*$ is not commutative.
\end{proof}

\begin{rem}\label{rem:elduque}
The same three coefficients appear in \cite{El22}, but in a different position. There the basis $z_a$ is indexed by the eight nonzero \emph{vectors} of $\F_3^2$, with $z_a*z_b=c(\det(a,b))\,z_{a+b}$ for $a+b\neq0$ and zero otherwise, and the norm is isotropic. Here we have nine \emph{points}, and three independent points instead of $a+b$. The two descriptions are exchanged by the Fourier transform on $\F_3^2$, which over the reals is not available. We can then say that one rule governs both worlds: on the vectors it gives the split Okubo algebra, on the points it gives $E_8$.
\end{rem}

\section{The points are intrinsic}
We started from nine points in order to define a product. We now go in the opposite direction. Suppose that only the lattice and the product are known: where are the points? The answer comes from the analogue of Fermat's little theorem $x^3\equiv x$ modulo three.

Let $*$ be any integral symmetric composition on $E_8$, i.e., a product with values in $L$ such that $n(x*y)=n(x)n(y)$ and $\ip{x*y}{z}=\ip{x}{y*z}$, and consider the integral cubic form
\begin{equation}
g(x)=\ip{x}{x*x}.
\end{equation}
By the associativity of the norm, the mixed terms of $g(x+y)$ can be grouped by three,
\begin{equation}\label{eq:g}
g(x+y)=g(x)+g(y)+3\ip{x*x}{y}+3\ip{x}{y*y},
\end{equation}
and hence $g$ is \emph{linear} modulo three. As $L$ is unimodular, there is one and only one class $\kappa\in L/3L$ such that
\begin{equation}
g(x)\equiv\ip{\kappa}{x}\pmod 3\qquad\text{for all }x\in L .
\end{equation}
We call it the \emph{class of the cube}. It depends only on the product, and it is preserved by all automorphisms.

\begin{thm}\label{thm:fermat}
Consider the shortest vectors of the class of the cube on $E_8$, for the para-octonionic product of the Coxeter--Dickson order and for the product of the areas.
\begin{enumerate}
\item For the para-octonionic product there is only one, the paraunit, with squared length $2$.
\item For the Okubo product there are nine, with squared length $8$ and mutual products $-1$, namely the vectors
\begin{equation}\label{eq:w}
w_p=3\delta_p-\tfrac13\one=\sum_{\ell\ni p}e_\ell ,\qquad p\in\A.
\end{equation}
\end{enumerate}
In particular the nine points are determined by the lattice and the product, and so are the lines, as the lines through $p$ are the idempotents $e$ with $\ip{e}{w_p}=2$.
\end{thm}
\begin{proof}
(1) Here $x*x=\overline{x}^{\,2}$ and $g(x)$ is the trace of $x^3$. If $t$ is the trace of $x$, from $x^2=tx-n(x)$ we obtain $g(x)=t^3-3t\,n(x)\equiv t=\ip{1}{x}$. If $v\neq1$ is another vector of $1+3L$ with $\ip vv\leq2$, then $v-1$ is a nonzero element of $3L$ of squared length at most $8$, while the nonzero vectors of $3L$ have squared length at least $18$.

(2) Since $g$ is linear modulo three, it is enough to know it on a set of generators. On $\delta_p-\delta_q$ all the areas vanish, so that $T=(1-1)^3=0$ and $g=0$; on the lines we have $g(e_\ell)=2$. The vector $w_p$ has product $\pm3$ or $0$ with the roots of $A_8$, and $\ip{w_p}{e_\ell}=2$ for $\ell\ni p$; therefore $w_p\in\kappa$. The equality in (\ref{eq:w}) holds since four lines pass through $p$ and exactly one of them through any other point. Let now $x\in\kappa$ and $y=x+\frac13\one$. The elements of $3L$ are integral functions with all values congruent modulo three, so $y$ is an integral function with all values congruent modulo three and with sum $3$, and $\ip xx=\sum y_q^2-1$. If the values are divisible by three, then $y=3m$ with $m$ integral and $\sum m_q=1$; hence $\sum y_q^2\geq9$, with equality only for $y=3\delta_p$. If they are not divisible by three then every $y_q^2\geq1$, and $\sum y_q^2=9$ would require $y=\pm\one$, with sum $\pm9$. The minimum is thus $8$, and it is attained only at the nine vectors $w_p$. The remaining statements are immediate.
\end{proof}

\begin{cor}\label{cor:aut}
The automorphism group of $(E_8,*)$ is exactly $\ASL_2(3)$, of order $216$.
\end{cor}
\begin{proof}
In a symmetric composition $(x*x)*x=n(x)x$, and thus an automorphism is an isometry. It preserves the class of the cube and permutes the nine vectors $w_p$, which generate $W$ over the reals; hence it is determined by a permutation of the points. As it permutes also the idempotents, the permutation sends lines into lines, i.e., it belongs to $\AGL_2(3)$. By Corollary~\ref{cor:sym} the maps with determinant minus one are anti-automorphisms, and they cannot be also automorphisms since the product is not commutative.
\end{proof}

This order agrees with the one stated in \cite{Si26}. The dichotomy between the two symmetric compositions of $E_8$ is then very simple, once we look at the prime three: the para-octonions have \emph{one} centre, and the Okubo algebra has \emph{nine}. The kernel of $g$ modulo three is a canonical sublattice of index three; in the Okubo case it is $A_8$, which is therefore singled out by the product.

\begin{rem}\label{rem:sic}
In the matrix model $w_p$ is $3A_p-1$, so that $-\frac12w_p=3P_p-1$ with $P_p=\frac12(1-A_p)$ a projector of rank one. The nine elements $-\frac12w_p$ are then idempotents of the \emph{real} Okubo algebra which are not integral, and since $\Tr(P_pP_q)=\frac14$ for $p\neq q$ they form a symmetric informationally complete measurement of a qutrit, the one known as the Hesse SIC. The twelve integral idempotents are instead its four mutually unbiased bases \cite{Si26}. The relation between these two configurations is well known in quantum information \cite{St19}; here the first comes from the points and the second from the lines. We remark that being half-integral does not characterise the nine: $\frac12L$ contains $45$ nonintegral idempotents, and it is the class of the cube that selects them.
\end{rem}

\begin{rem}\label{rem:vinberg}
The sublattice $A_8$ gives the grading $\mathfrak e_8=\mathfrak{sl}_9\oplus\Lambda^3\C^9\oplus\Lambda^6\C^9$, whose second summand has the $84$ triples as weights. For each of the four directions consider the trivector given by the sum over the three parallel lines, such as $e_{123}+e_{456}+e_{789}$. Two lines with different directions are orthogonal roots, their sum is not a root, and hence the four trivectors commute in $\mathfrak e_8$. They are the well-known basis of the Cartan subspace found by Vinberg and Elashvili \cite{VE78,GS15}. As an implication, the four triangles of Okubo idempotents are the supports of this basis.
\end{rem}

\section{Verification}\label{sec:ver}
The proofs above do not depend on the computer. Only the comparison with the Coxeter--Dickson order and the number $45$ in Remark~\ref{rem:sic} do. Nonetheless all the statements were tested in exact arithmetic with four short scripts in Python without external libraries. They check that the $57\,600$ products of roots are roots; the composition law and the associativity of the norm, through $4096$ and $512$ polarised identities on a basis; the values of $g$ on the roots; the $216+216$ symmetries; the trace formula (\ref{eq:trace}) on all the $729$ triples; the class $\kappa$ against all the $26\,641$ vectors of $E_8$ with squared length at most $8$; and the four solutions of Theorem~\ref{thm:unique}, by linear elimination on the quadratic equations for the three free coefficients. They also find exactly $216$ isomorphisms with the product of \cite{Cor26} on the Coxeter--Dickson order that extend the choice of two generators.

\section{Conclusions and future developments}
We have seen that the Okubo product on $E_8$ can be defined by the areas of the triangles in a square of nine points, that no other composition product has the same symmetry, and that the square can be recovered from the product by looking at the cube modulo three. In our humble opinion this answers in a simple way the question of what replaces the Fano plane when the octonions are replaced by the Okubo algebra: for the octonions the seven points are imaginary units and the lines are the products, while here the lines are the idempotents, and the points are nine centres that the lattice sees only modulo three.

Several questions remain open. We have not explained why the integral structure and the Wigner function of a qutrit fit so well, and a conceptual reason would be welcome. The construction makes sense for every odd prime $p$, with the lattice $A_{p^2-1}$ and with the operators (\ref{eq:Ap}); the composition property is of course lost for $p>3$, but it would be interesting to know which lattices are obtained. Finally, the class of the cube is an invariant of any integral symmetric composition, also over other rings of integers, and it could be useful in those cases, such as the lattice $A_2^4$, where the products are not unique.

\section*{Use of Generative AI}
This draft was developed, checked and polished with the aid of Claude Opus 5.6 following the specific requests of the Author.


\begin{thebibliography}{99}
\bibitem{Co46} H. S. M. Coxeter, \emph{Integral Cayley numbers}, Duke Math. J. \textbf{13} (1946), 561--578.
\bibitem{CS99} J. H. Conway, N. J. A. Sloane, \emph{Sphere Packings, Lattices and Groups}, 3rd ed., Springer, New York, 1999.
\bibitem{CS03} J. H. Conway, D. A. Smith, \emph{On Quaternions and Octonions}, A K Peters, Natick, 2003.
\bibitem{Cor26} D. Corradetti, \emph{Integral elements of Okubo algebra and the $E_8$-lattice}, arXiv:2605.09333 (2026).
\bibitem{CM26} D. Corradetti, A. Marrani, \emph{Integral orders for the Okubo algebra and idempotent geometries of the $E_8$ lattice}, arXiv:2608.27762 (2026).
\bibitem{El18} A. Elduque, \emph{Order $3$ elements in $G_2$ and idempotents in symmetric composition algebras}, Canad. J. Math. \textbf{70} (2018), 1038--1075.
\bibitem{El22} A. Elduque, \emph{Okubo algebras with isotropic norm}, arXiv:2210.03456 (2022).
\bibitem{Gr06} D. Gross, \emph{Hudson's theorem for finite-dimensional quantum systems}, J. Math. Phys. \textbf{47} (2006), 122107.
\bibitem{GS15} L. Gruson, S. V. Sam, \emph{Alternating trilinear forms on a nine-dimensional space and degenerations of $(3,3)$-polarized Abelian surfaces}, arXiv:1301.5276.
\bibitem{KMRT} M.-A. Knus, A. Merkurjev, M. Rost, J.-P. Tignol, \emph{The Book of Involutions}, AMS Colloquium Publications \textbf{44}, 1998.
\bibitem{KT13} M.-A. Knus, J.-P. Tignol, \emph{Quadratic forms, compositions and triality over $\F_1$}, preprint (2012).
\bibitem{Ok78} S. Okubo, \emph{Pseudo-quaternion and pseudo-octonion algebras}, Hadronic J. \textbf{1} (1978), 1250--1278.
\bibitem{Pe69} H. P. Petersson, \emph{Eine Identit\"at f\"unften Grades, der gewisse Isotope von Kompositions-Algebren gen\"ugen}, Math. Z. \textbf{109} (1969), 217--238.
\bibitem{Si26} T. P. Singh, \emph{The generation automorphism of the octonions as an Okubo structure: an $E_8$ lattice, the Hessian family group, and four negative results for masses and mixing}, Zenodo (2026), doi:10.5281/zenodo.24387589.
\bibitem{St19} B. C. Stacey, \emph{Sporadic SICs and exceptional Lie algebras}, arXiv:1911.05809.
\bibitem{VE78} E. B. Vinberg, A. G. Elashvili, \emph{A classification of the three-vectors of nine-dimensional space}, Trudy Sem. Vektor. Tenzor. Anal. \textbf{18} (1978), 197--233.
\bibitem{Wo87} W. K. Wootters, \emph{A Wigner-function formulation of finite-state quantum mechanics}, Ann. Phys. \textbf{176} (1987), 1--21.
\end{thebibliography}
\end{document}